\documentclass[12pt,letterpaper]{article}
\usepackage[T1]{fontenc}
\usepackage{lmodern}
\usepackage[margin=1in]{geometry}
\usepackage{amsmath,amssymb,amsthm,mathtools}
\usepackage{needspace}
\usepackage{microtype}
\usepackage{authblk}
\usepackage[hidelinks,pdfencoding=auto]{hyperref}
\usepackage[nameinlink,noabbrev]{cleveref}
\hypersetup{pdftitle={The degree distribution of random irregular subgraphs},pdfauthor={Jianfeng Hou, Caiyun Hu, Hezhi Wang},pdfsubject={Concentration of degree counts in random spanning subgraphs}}
\AddToHook{env/proof/begin}{%
  \setlength{\abovedisplayskip}{7pt plus 2pt minus 2pt}%
  \setlength{\belowdisplayskip}{7pt plus 2pt minus 2pt}%
  \setlength{\abovedisplayshortskip}{7pt plus 2pt minus 2pt}%
  \setlength{\belowdisplayshortskip}{7pt plus 2pt minus 2pt}%
}
\allowdisplaybreaks[1]
\newtheorem{theorem}{Theorem}[section]
\newtheorem{lemma}[theorem]{Lemma}
\newtheorem{corollary}[theorem]{Corollary}

\theoremstyle{remark}

\crefname{theorem}{Theorem}{Theorems}
\Crefname{theorem}{Theorem}{Theorems}
\crefname{lemma}{Lemma}{Lemmas}
\Crefname{lemma}{Lemma}{Lemmas}
\crefname{corollary}{Corollary}{Corollaries}
\Crefname{corollary}{Corollary}{Corollaries}
\crefname{proposition}{Proposition}{Propositions}
\Crefname{proposition}{Proposition}{Propositions}
\crefname{conjecture}{Conjecture}{Conjectures}
\Crefname{conjecture}{Conjecture}{Conjectures}
\crefname{remark}{Remark}{Remarks}
\Crefname{remark}{Remark}{Remarks}
\crefname{section}{Section}{Sections}
\Crefname{section}{Section}{Sections}
\newcommand{\E}{\mathbb E}
\newcommand{\PP}{\mathbb P}
\newcommand{\Var}{\operatorname{Var}}
\newcommand{\Cov}{\operatorname{Cov}}
\newcommand{\Bin}{\operatorname{Bin}}

\newcommand{\Beta}{\operatorname{Beta}}

\newcommand{\ind}{\mathbf 1}
\newcommand{\sig}{\boldsymbol{\sigma}}
\newcommand{\R}{\mathbb R}

\newcommand{\ip}[2]{\left\langle #1,#2\right\rangle}

\title{\bfseries The degree distribution of random irregular subgraphs}
\author[1]{Jianfeng Hou\thanks{Email:
  \href{mailto:jfhou@fzu.edu.cn}{\texttt{jfhou@fzu.edu.cn}}}}
\author[1]{Caiyun Hu\thanks{Email:
  \href{mailto:hucaiyun.fzu@gmail.com}{\texttt{hucaiyun.fzu@gmail.com}}}}
\author[1]{Hezhi Wang\thanks{Email:
  \href{mailto:wanghezhi128@gmail.com}{\texttt{wanghezhi128@gmail.com}}}}
\affil[1]{Center for Discrete Mathematics, Fuzhou University, Fujian, China}
\date{\today}

\begin{document}
\maketitle
\begin{abstract}
In the irregular random subgraph $H$ of a simple $d$-regular graph on
$n$ vertices, each degree class has expected size $\mu=n/(d+1)$.
We prove that if $d\to\infty$ and $\log d=o(\mu)$, then for every fixed
$\varepsilon>0$, with high probability all degree counts differ from $\mu$
by at most $(2+\varepsilon)\sqrt{\mu\log d}$. The leading constant $2$ is
best possible.
As a consequence, we resolve a conjecture of Fox, Luo and Pham.
\end{abstract}


\section{Introduction}\label{sec:intro}

Let $G$ be a simple $n$-vertex $d$-regular graph.
A natural question is how evenly the degrees $0,\ldots,d$ can occur in a
spanning subgraph of $G$. Frieze, Gould, Karo\'nski and Pfender~\cite{FGKP} introduced a
random spanning subgraph model of $G$ in which each vertex $v$ independently
receives a uniform random weight $x_v$ on $[0,1]$. The resulting
random spanning subgraph $H=H(G)$ has edge set
\begingroup%
\addtolength{\abovedisplayskip}{-3pt}%
\begin{equation}\label{eq:model}
 E(H)=\{uv\in E(G):x_u+x_v\ge1\}.
\end{equation}
\endgroup%
Fox, Luo and Pham~\cite{FLP} call $H(G)$ the \emph{irregular random
subgraph} of $G$ and observe that for each vertex $v$ of $G$
and each $k\in\{0,\ldots,d\}$,
\begin{equation}\label{eq:marginal}
 \PP(d_H(v)=k)=\frac1{d+1},
\end{equation}
where $d_H(v)$ denotes the degree of $v$ in $H$. 
For a spanning subgraph $F$ of $G$, let $m_k(F)$ denote the number
of vertices of degree $k$ in $F$. It follows from~\eqref{eq:marginal}
that
\[
\mathbb E[m_k(H)]=\mu:=\frac{n}{d+1}
\qquad\text{for every }0\le k\le d.
\]
We write 
\[
D(F)=\max_{0\le k\le d}|m_k(F)-\mu|
\] for the maximum
absolute deviation of the degree counts in $F$ from $\mu$.

Several works have studied $D(F)$ when $F$ is a spanning subgraph of regular graphs. Alon and Wei~\cite{AW}
conjectured that every $d$-regular graph $G$ has a spanning subgraph
$F$ satisfying $D(F)\le2$. For partial results on this conjecture,
see~\cite{CTW,MX}. Montgomery, Pokrovskiy and Sudakov~\cite{MPS}
proved that one can choose $F$ with $D(F)=o(\mu)$ whenever
$d=o(n)$.

For the irregular random subgraph $H$ of a $d$-regular graph, Alon and Wei~\cite{AW}
showed that $D(H)=o(\mu)$ with high probability when
$d=o((n/\log n)^{1/3})$. Fox, Luo and Pham~\cite{FLP} extended
this result to $d=o(\sqrt n)$ by bounding the variances of the
degree counts, and further to $d=o(n/(\log n)^{12})$ using a
martingale Bernstein inequality. They conjectured that the exponent
$12$ in the denominator could be reduced to $1$. Our main result
establishes a sharp quantitative bound on $D(H)$, which in particular
resolves their conjecture.

\Needspace{9\baselineskip}
\begin{theorem}\label[theorem]{thm:sharp}
Let $G=G_n$ be a simple $d$-regular graph on $n$ vertices.
Suppose that $d\to\infty$ and $\mu/\log d\to\infty$ as
$n\to\infty$, where $\mu=n/(d+1)$.
Then, for every fixed $\eta>0$, the irregular random subgraph
$H=H(G)$ satisfies
\begin{equation}\label{eq:sharp-upper}
 \PP\left(D(H)>(2+\eta)\sqrt{\mu\log d}\right)
 \longrightarrow0.
\end{equation}
Moreover, the leading constant $2$ in \eqref{eq:sharp-upper}
is best possible.
\end{theorem}

As an immediate consequence, we obtain the following conjecture
of Fox, Luo and Pham~\cite{FLP}.

\begin{corollary}[Fox--Luo--Pham Conjecture]
\label[corollary]{cor:flp}
Let $G=G_n$ be a simple $d$-regular graph on $n$ vertices. Suppose that
$d=o(n/\log n)$ as $n\to\infty$. Then, with probability tending to $1$,
the irregular random subgraph $H=H(G)$ has asymptotically $n/(d+1)$
vertices of each degree $0,\ldots,d$.
\end{corollary}

\Cref{sec:prelim} introduces the conditioning framework and the
probabilistic tools. In \cref{sec:sharp}, we prove \cref{thm:sharp}
and conclude with the proof of \cref{cor:flp}.

\Needspace{5\baselineskip}
\section{Preliminaries}\label{sec:prelim}

Let $G=(V,E)$ be a  graph. For $v\in V$, the
\emph{neighborhood} $N_G(v)=\{u\in V:uv\in E\}$ consists of the vertices
\emph{adjacent} to $v$, and the \emph{closed neighborhood} is
$N_G[v]=N_G(v)\cup\{v\}$. Let $d_G(v)=|N_G(v)|$ be the degree of $v$. 
We call a graph $F$ a \emph{subgraph} of $G$ if $V(F)\subseteq V$
and $E(F)\subseteq E$, and a \emph{spanning subgraph} if in addition $V(F)=V$.
A \emph{path} is a sequence of distinct vertices with consecutive vertices
adjacent. We call a graph \emph{connected} if every
pair of its vertices is joined by a path. A \emph{component}
of a graph is a maximal connected subgraph.
The \emph{distance} between two vertices of $G$ is the number
of edges in a shortest path joining them, or infinite  if they belong to
different components.
The \emph{disjoint union} of graphs on pairwise disjoint vertex sets
is the graph consisting of all their vertices and edges.

Next, we introduce some probability notation.
An \emph{event} $A$ is a measurable set of outcomes, and $\PP(A)$
denotes its probability. The \emph{indicator} $\ind_A$ equals $1$ on $A$
and $0$ otherwise.
Let $X$ and $Y$ be random variables. We write $\E[X]$ for the \emph{expectation} of $X$ and $\Var(X)=\E[X^2]-\E[X]^2$ for its \emph{variance}.
The \emph{covariance} of $X$ and $Y$ is denoted by
$\Cov(X,Y)=\E[XY]-\E[X]\E[Y]$.
We write $X\sim\mathcal D$ if $X$ has distribution $\mathcal D$.
The notation $\Bin(m,p)$ denotes the \emph{binomial distribution} for
the number of successes in $m$ independent trials, each with success
probability~$p$.\looseness=-1

Let $G=(V,E)$  be a simple $d$-regular graph. To get an irregular random subgraph of $G$, we generate the weight $x_v$
at each vertex $v\in V$ by drawing a label $\sigma_v$ uniformly from
$\{0,1\}$ and an independent uniform variable $U_v$ on $[0,1]$.
We sample the pairs $(\sigma_v,U_v)$ independently across vertices and set
\[
x_v=(\sigma_v+U_v)/2.
\]
Then $x_v$ is
uniform on $[0,1/2]$ when $\sigma_v=0$ and on $[1/2,1]$ when
$\sigma_v=1$. This implies that $x_v$ are independent and
uniform on $[0,1]$. Using these weights in the edge
rule~\eqref{eq:model}, we obtain $H=H(G)$.

Write $\sig=(\sigma_v)_{v\in V}$  for the \emph{label vector}  and partition $V$ as
\mbox{$V=V_0\cup V_1$}, where \mbox{$V_a=\{v\in V:\sigma_v=a\}$} for
$a\in\{0,1\}$. By~\eqref{eq:model}, $H$ contains all edges of $G$ within
$V_1$ and almost surely none within $V_0$.
An edge of $G$ with one endpoint in each of $V_0$ and $V_1$
is called a \emph{cross edge}. A cross edge $uv$ is retained exactly when
$U_u+U_v\ge1$.
For $v\in V_a$, let $q_v=|N_G(v)\cap V_{1-a}|$. Counting the edges of
$H$ incident to $v$, we obtain
\begin{equation}\label{eq:conditional-degree}
 d_H(v)=a(d-q_v)+
 \sum_{u\in N_G(v)\cap V_{1-a}}\ind_{\{U_u+U_v\ge1\}}.
\end{equation}
Fix $a\in\{0,1\}$ and condition on $\sig$ and $(U_u)_{u\in V_{1-a}}$.
By~\eqref{eq:conditional-degree}, each $d_H(v)$ with $v\in V_a$
depends only on $U_v$.
For $k\in\{0,\ldots,d\}$ and $v\in V_a$, define
\begin{equation}\label{eq:pdef}
 p_{v,a}(k)=\PP\left(d_H(v)=k\mid
 \sig,(U_u)_{u\in V_{1-a}}\right).
\end{equation}
Under the conditioning in~\eqref{eq:pdef}, the variables
$(U_v)_{v\in V_a}$ remain independent and uniform on $[0,1]$.
Thus the indicators $\ind_{\{d_H(v)=k\}}$, $v\in V_a$, are conditionally
independent Bernoulli variables with success probabilities $p_{v,a}(k)$.

By~\eqref{eq:conditional-degree}, a vertex $v\in V_a$ has degree $k$ in $H$
if and only if exactly $\ell=k-a(d-q_v)$ cross edges incident to $v$ are retained.
If $\ell<0$ or $\ell>q_v$, then $p_{v,a}(k)=0$. Suppose $0\le\ell\le q_v$.
A cross edge $uv$ is retained exactly when $U_v\ge1-U_u$.
Write $t_1,\ldots,t_{q_v}$ for the values $1-U_u$ with
$u\in N_G(v)\cap V_{1-a}$, in nondecreasing order.
Set $t_0=0$ and $t_{q_v+1}=1$.
Exactly $\ell$ cross edges incident to $v$ are retained if and only if
$t_\ell\le U_v<t_{\ell+1}$, almost surely. Since $U_v$ is uniform on $[0,1]$,
we obtain the spacing representation
\begin{equation}\label{eq:p-spacing}
 p_{v,a}(k)
 =\PP\left(t_\ell\le U_v<t_{\ell+1}\mid
 \sig,(U_u)_{u\in V_{1-a}}\right)
 =t_{\ell+1}-t_\ell.
\end{equation}

If $v,w\in V_a$ have a common neighbor $u\in V_{1-a}$,
$p_{v,a}(k)$ and $p_{w,a}(k)$ may both depend on $1-U_u$
and need not be independent. In the proof of \cref{thm:sharp}, we use
Finner's inequality to bound expectations of products of factors
involving $p_{v,a}(k)$.
For related concentration bounds, see~\cite{GLSS,Janson,PRW}.

\begin{lemma}[Finner~\cite{Finner}]\label[lemma]{lem:finner}
Let $(Z_u)_{u\in V}$ be independent random variables and let $r\ge1$
be an integer. For each $v\in V$, let $I_v\subseteq V$ and let $F_v$
be a nonnegative random variable depending only on $(Z_u)_{u\in I_v}$.
If $\lvert\{v\in V:u\in I_v\}\rvert\le r$ for every $u\in V$, then
\[
 \E\!\left[\prod_{v\in V}F_v\right]
 \le\prod_{v\in V}\bigl(\E[F_v^r]\bigr)^{1/r}.
\]
\end{lemma}

\begin{lemma}[Pyke~\cite{Pyke}]\label[lemma]{lem:spacing}
Let $q\ge0$ be an integer. Write $t_1\le\cdots\le t_q$ for the values of $q$
independent uniform random variables on $[0,1]$, in nondecreasing order.
Set $t_0=0$ and $t_{q+1}=1$. For a fixed $\ell\in\{0,\ldots,q\}$, put
$S=t_{\ell+1}-t_\ell$. If $q\ge1$, then $S\sim\Beta(1,q)$, with density
$q(1-s)^{q-1}$ on $(0,1)$. When $q=0$, $S=1$. In both cases,
$\E[S]=1/(q+1)$.
\end{lemma}

All logarithms are natural
unless a base is indicated, and implicit constants are absolute unless
stated otherwise.

\section{\texorpdfstring
  {Proofs of \cref{thm:sharp} and \cref{cor:flp}}
  {Proofs of Theorem \ref{thm:sharp} and Corollary \ref{cor:flp}}}
\label{sec:sharp}

In this section, we prove Theorem \ref{thm:sharp} and Corollary \ref{cor:flp}. First, we give some notations and useful lemmas.

Let $H$ be the irregular random subgraph of a $d$-regular graph $G=(V,E)$. Set 
\[
 T=\bigl\{v\in V:|q_u-d/2|\le2\sqrt{d\log d}
       \text{ for every }u\in N_G[v]\bigr\}.
\]
For $0\le k\le d$, write $m_k(H)=Y_k+Z_k$ with
\[
 Y_k=|\{v\in T:d_H(v)=k\}|,\qquad
 Z_k=|\{v\in V\setminus T:d_H(v)=k\}|.
\]
Let $f_v(k)=\PP(d_H(v)=k\mid\sig)$ for $v\in V$ and $0\le k\le d$.
We write the conditional means of $m_k(H)$, $Y_k$ and $Z_k$ as
\[
 \alpha_k=\E[m_k(H)\mid\sig]=\sum_{v\in V}f_v(k),\qquad
 \beta_k=\E[Y_k\mid\sig],\qquad
 \gamma_k=\E[Z_k\mid\sig].
\]
Since $\alpha_k=\beta_k+\gamma_k$, we have
\begin{equation}\label{eq:three-parts}
 m_k(H)-\mu=(Y_k-\beta_k)+(\alpha_k-\mu)+(Z_k-\gamma_k).
\end{equation}
The next lemma, proved in Appendix~\ref{app:preparatory-errors}
via routine second-moment calculations, shows that $\alpha_k-\mu$
and $Z_k-\gamma_k$ are negligible on the scale $\sqrt{\mu\log d}$,
uniformly in $k$. Together with \eqref{eq:three-parts}, this reduces
the proof of \eqref{eq:sharp-upper} to controlling $Y_k-\beta_k$.

\begin{lemma}\label[lemma]{lem:preparatory-errors}
Let $G=(V,E)$ be a simple $d$-regular graph on $n$ vertices with
$d\ge1$. Put $\mu=n/(d+1)$. For every fixed $\varepsilon>0$,
\[
 \PP\left(\max_{0\le k\le d}|\alpha_k-\mu|
       +\max_{0\le k\le d}|Z_k-\gamma_k|
       \ge\varepsilon\sqrt{\mu\log d}\right)\longrightarrow0
 \qquad\text{as }d\to\infty.
\]
\end{lemma}

To control the remaining term $Y_k-\beta_k$, we will bound its
conditional exponential moment using Finner's inequality and
\cref{lem:spacing-geometric} below.

\begin{lemma}\label[lemma]{lem:spacing-geometric}
For positive integers $q$ and $r$, let $P\sim\Beta(1,q)$ and define
$\theta=r/(q+1)$.
If~\mbox{$-1<b<1/\theta$}, then
$\E[(1+bP)^r]\le 1/(1-\theta b)$.
\end{lemma}

\begin{proof}
Set $h=\theta b$. Since $b>-1$ and $h<1$, both $1+bx$ and $1-hx$
are positive for $0\le x\le1$. Applying $\log(1+y)\le y$ with
$y=bx$ and $y=-hx$, we obtain
\[
 (1+bx)^r\le e^{rbx}=e^{(q+1)hx}\le(1-hx)^{-(q+1)}.
\]
Under the substitution $u=(1-x)/(1-hx)$, we have
$du=-(1-h)(1-hx)^{-2}\,dx$. Integrating the pointwise bound against
the density of $P$ and changing variables, we obtain
\[
 \E[(1+bP)^r]
 \le q\int_0^1\frac{(1-x)^{q-1}}{(1-hx)^{q+1}}\,dx
 =\frac{q}{1-h}\int_0^1 u^{q-1}\,du
 =\frac1{1-\theta b}.\qedhere
\]
\end{proof}

\Needspace{4\baselineskip}
\begin{proof}[Proof of \cref{thm:sharp}]
Throughout the proof, we take limits as $d\to\infty$ with $\mu/\log d\to\infty$.
Fix $\eta>0$ and set $s=\sqrt{\mu\log d}$, $t=(2+\eta/2)s$.
By \cref{lem:preparatory-errors} with $\varepsilon=\eta/8$,
both $|\alpha_k-\mu|$ and $|Z_k-\gamma_k|$ are at most $\eta s/8$
for all $0\le k\le d$ simultaneously, with high probability.
Since $t+\eta s/4<(2+\eta)s$, it suffices by~\eqref{eq:three-parts} to show that
\[
 \PP\left(\max_{0\le k\le d}|Y_k-\beta_k|\ge t\right)=o(1).
\]

\Needspace{6\baselineskip}
For a label vector $\boldsymbol{\tau}$, write $\alpha_k(\boldsymbol{\tau})$
for the value of $\alpha_k$ at $\sig=\boldsymbol{\tau}$. We partition
the label space into
\[
 \mathcal S=\bigl\{\boldsymbol{\tau}\in\{0,1\}^V:
   \max_{0\le k\le d}\alpha_k(\boldsymbol{\tau})\le\mu+\eta s/8\bigr\},
 \qquad \mathcal S^c=\{0,1\}^V\setminus\mathcal S.
\]
By \cref{lem:preparatory-errors}, $\PP(\sig\in\mathcal S)=1-o(1)$ and
$\PP(\sig\in\mathcal S^c)=o(1)$. For the conditional estimates below,
fix an arbitrary $\sig\in\mathcal S$. We take conditional expectations in
$0\le Y_k\le m_k(H)$ and use $s/\mu=\sqrt{\log d/\mu}\to0$ to obtain
for all $0\le k\le d$
\begin{equation}\label{eq:beta-upper}
 0\le\beta_k\le\alpha_k\le\mu+\eta s/8=(1+o(1))\mu.
\end{equation}
To estimate
$\PP(\max_{0\le k\le d}|Y_k-\beta_k|\ge t\mid\sig)$ uniformly over $\sig\in\mathcal S$, we use the conditional exponential moments of $Y_k-\beta_k$.
For $a\in\{0,1\}$ and $0\le k\le d$, set
\[
 Y_{a,k}=|\{v\in T\cap V_a:d_H(v)=k\}|,\qquad
 \beta_{a,k}=\E[Y_{a,k}\mid\sig].
\]
Then $Y_k-\beta_k=(Y_{0,k}-\beta_{0,k})+(Y_{1,k}-\beta_{1,k})$.

For $v\in T\cap V_a$, put $\ell=k-a(d-q_v)$.
By~\eqref{eq:conditional-degree}, $f_v(k)=0$ if $\ell<0$ or $\ell>q_v$.
When $0\le\ell\le q_v$, we take conditional expectations
in~\eqref{eq:p-spacing} with $\sig\in\mathcal S$ fixed
and use \cref{lem:spacing} to obtain
$f_v(k)=\E[p_{v,a}(k)\mid\sig]=1/(q_v+1)$.
Thus, with $T_{a,k}=\{v\in T\cap V_a:f_v(k)>0\}$, we have
\begin{equation}\label{eq:sharp-side-mean}
 \beta_{a,k}=\sum_{v\in T\cap V_a}f_v(k)
 =\sum_{v\in T_{a,k}}\frac1{q_v+1}.
\end{equation}

\Needspace{4\baselineskip}
Since $f_v(k)=0$ for $v\in(T\cap V_a)\setminus T_{a,k}$, we have the almost sure identity
\[
 Y_{a,k}=\sum_{v\in T_{a,k}}\ind_{\{d_H(v)=k\}}.
\]
Condition further on $(U_u)_{u\in V_{1-a}}$.
With $a(d-q_v)$ and the thresholds $1-U_u$ in~\eqref{eq:conditional-degree}
fixed, the indicators $\ind_{\{d_H(v)=k\}}$, $v\in T_{a,k}$,
depend only on their respective $U_v$. Since $(U_v)_{v\in T_{a,k}}$ remain independent, the indicators
are conditionally independent with success probabilities $p_{v,a}(k)$ as in~\eqref{eq:pdef}.
Taking $\lambda=t/(2\mu)$ and $z=\pm\lambda$, we have
\begin{align}
 \E\!\left[e^{zY_{a,k}}\mid\sig,(U_u)_{u\in V_{1-a}}\right]
 &=\prod_{v\in T_{a,k}}\bigl(1-p_{v,a}(k)+e^z p_{v,a}(k)\bigr)\notag\\
 &=\prod_{v\in T_{a,k}}\bigl(1+(e^z-1)p_{v,a}(k)\bigr).\label{eq:conditional-product}
\end{align}
With only $\sig$ fixed, we take conditional expectations on both sides
of~\eqref{eq:conditional-product} to obtain
\begin{equation}\label{eq:side-product-expectation}
 \E[e^{zY_{a,k}}\mid\sig]
 =\E\!\left[\prod_{v\in T_{a,k}}\bigl(1+(e^z-1)p_{v,a}(k)\bigr)\,\middle|\,\sig\right].
\end{equation}
To bound the conditional expectation in~\eqref{eq:side-product-expectation},
write $F_v=1+(e^z-1)p_{v,a}(k)$ for $v\in T_{a,k}$.
By~\eqref{eq:p-spacing}, each $U_u$ with $u\in V_{1-a}$ occurs in at most
$|N_G(u)\cap T_{a,k}|$ of the $F_v$.
For every $u\in V_{1-a}$, we have $|N_G(u)\cap T_{a,k}|\le\rho$,
where $\rho=\lceil d/2+2\sqrt{d\log d}\rceil$.
Since $(U_u)_{u\in V_{1-a}}$ are independent given the label vector $\sig\in\mathcal S$, we apply \cref{lem:finner} with $r=\rho$ to obtain the first inequality below. For sufficiently large $d$, we have
\begin{align}
 \E[e^{zY_{a,k}}\mid\sig]
 &\le\prod_{v\in T_{a,k}}
 \left(\E[(1+(e^z-1)p_{v,a}(k))^\rho\mid\sig]\right)^{1/\rho}\notag\\
 &\le\prod_{v\in T_{a,k}}
 \left(1-\frac{\rho}{q_v+1}(e^z-1)\right)^{-1/\rho}.\label{eq:conditional-finner}
\end{align}

\noindent
Indeed, to bound $\E[F_v^\rho\mid\sig]$ by \cref{lem:spacing-geometric},
we first show that $p_{v,a}(k)$ has a Beta distribution given $\sig$.
For $v\in T_{a,k}\subseteq T$, we have $q_v=d/2+O(\sqrt{d\log d})$
and hence $q_v\ge1$ for large $d$.
Applying \cref{lem:spacing} to the spacing in~\eqref{eq:p-spacing}, we obtain
$p_{v,a}(k)\mid\sig\sim\Beta(1,q_v)$.
Put $b=e^z-1$. Since $|z|=\lambda\to0$ and $\theta_v:=\rho/(q_v+1)=1+O(\sqrt{\log d/d})$
uniformly for $v\in T$, we have $-1<b<1/\theta_v$ for sufficiently large $d$.
With $\sig$ fixed, we therefore apply
\cref{lem:spacing-geometric} with $P=p_{v,a}(k)$, $q=q_v$ and $r=\rho$
to obtain the second inequality in~\eqref{eq:conditional-finner}.

After taking logarithms in~\eqref{eq:conditional-finner}, we subtract
$z\beta_{a,k}$ from both sides. Substituting $\beta_{a,k}=\rho^{-1}\sum_{v\in T_{a,k}}\theta_v$
from~\eqref{eq:sharp-side-mean}, we obtain
\[
 \log\E[e^{z(Y_{a,k}-\beta_{a,k})}\mid\sig]
 \le\frac1\rho\sum_{v\in T_{a,k}}
 \left[-\log\bigl(1-\theta_v(e^z-1)\bigr)-\theta_v z\right].
\]
To estimate the sum over $T_{a,k}$, we expand each summand at $z=0$
and use~\eqref{eq:sharp-side-mean} to sum the coefficients $\theta_v/\rho$.
Since $\theta_v=1+O(\sqrt{\log d/d})$ for $v\in T$, the implicit constant in
the $O(|z|)$ term in~\eqref{eq:sharp-side} is independent of $v$.
Thus, for $z=\pm\lambda$,
\begin{align}
 \log\E[e^{z(Y_{a,k}-\beta_{a,k})}\mid\sig]
 &\le\frac{z^2}{\rho}\sum_{v\in T_{a,k}}\theta_v
 \left(\frac{1+\theta_v}{2}+O(|z|)\right)\notag\\
 &\le\bigl(1+O(\sqrt{\log d/d}+\lambda)\bigr)\beta_{a,k}\lambda^2\notag\\
 &=(1+o(1))\beta_{a,k}\lambda^2.\label{eq:sharp-side}
\end{align}

By~\eqref{eq:conditional-degree}, almost surely
$d_H(v)\le q_v\le\rho$ for $v\in T\cap V_0$
and $d_H(v)\ge d-q_v\ge d-\rho$ for $v\in T\cap V_1$. Thus both groups can
contribute to $Y_k$ only when $k\in\mathcal C_d$, where
\begin{equation}\label{eq:central}
 \mathcal C_d=\{k\in\{0,\ldots,d\}:d-\rho\le k\le\rho\},
 \qquad |\mathcal C_d|\le4\sqrt{d\log d}+3=O(\sqrt{d\log d}).
\end{equation}
For $k\notin\mathcal C_d$, at least one of $Y_{0,k}-\beta_{0,k}$ and
$Y_{1,k}-\beta_{1,k}$ vanishes almost surely.
Applying~\eqref{eq:sharp-side} to the remaining summand, we obtain
\[
 \log\E[e^{\pm\lambda(Y_k-\beta_k)}\mid\sig]
 \le(1+o(1))\beta_k\lambda^2.
\]
If $k\in\mathcal C_d$, we combine~\eqref{eq:sharp-side} for $a=0,1$
by conditional Cauchy--Schwarz and obtain
\[
 \log\E\!\left[e^{\pm(\lambda/2)(Y_k-\beta_k)}\mid\sig\right]
 \le\frac12\sum_{a=0}^1\log\E[e^{\pm\lambda(Y_{a,k}-\beta_{a,k})}\mid\sig]
 \le(1+o(1))\frac{\beta_k\lambda^2}{2}.
\]

\Needspace{6\baselineskip}
We apply the exponential Markov inequality at $\pm\lambda$
for \mbox{$k\notin\mathcal C_d$} and at $\pm\lambda/2$ for \mbox{$k\in\mathcal C_d$}.
By~\eqref{eq:beta-upper}, the leading exponents are
$-\lambda t+\mu\lambda^2$ for $k\notin\mathcal C_d$ and
$-\lambda t/2+\mu\lambda^2/2$ for $k\in\mathcal C_d$.
Substituting $\lambda=t/(2\mu)$, we obtain
\[
 \begin{aligned}
  \PP(|Y_k-\beta_k|\ge t\mid\sig)
  &\le 2e^{-t^2/(4\mu)+o(\log d)} &&\text{for } k\notin\mathcal C_d,\\
  \PP(|Y_k-\beta_k|\ge t\mid\sig)
  &\le 2e^{-t^2/(8\mu)+o(\log d)} &&\text{for } k\in\mathcal C_d.
 \end{aligned}
\]
Write $t^2/(4\mu)=c\log d$, where $c=(1+\eta/4)^2>1$.
Taking a union bound over $k$ and using~\eqref{eq:central}, we obtain
\[
 \PP\!\left(\max_{0\le k\le d}|Y_k-\beta_k|\ge t\,\middle|\,\sig\right)
 \le O(d)\,d^{-c+o(1)}
   + O(\sqrt{d\log d})\,d^{-c/2+o(1)}
 =o(1),
\]
uniformly in $G$ and $\sig\in\mathcal S$.

\Needspace{5\baselineskip}
Taking expectations over $\sig$ and bounding the conditional probability
by $1$ when $\sig\in\mathcal S^c$, we obtain
\[
 \PP\left(\max_{0\le k\le d}|Y_k-\beta_k|\ge t\right)
 \le o(1)+\PP(\sig\in\mathcal S^c)=o(1).
\]
This proves~\eqref{eq:sharp-upper}.

It remains to show that $2$ cannot be replaced by a smaller constant in~\eqref{eq:sharp-upper}.
Put $r=\lceil(\log d)^2\rceil$. We construct connected simple
$d$-regular graphs $G_d$ on $r(d+1)$ vertices such that, for every fixed $0<\kappa<2$,
\begin{equation}\label{eq:optimal}
 \PP\bigl(D(H(G_d))\ge\kappa\sqrt{r\log d}\bigr)\longrightarrow1
 \qquad\text{as }d\to\infty.
\end{equation}
The graphs $G_d$ have $n=r(d+1)$ vertices, so $\mu=n/(d+1)=r$ and
$\mu/\log d\ge\log d\to\infty$ as $d\to\infty$.

Let $K_m$ denote the complete graph on $m$ vertices,
with an edge between every pair of distinct vertices. Take $F$ to be the
disjoint union of $r$ copies of $K_{d+1}$ and fix an edge $a_ib_i$
in the $i$th copy for $1\le i\le r$.
We obtain $G_d$ by deleting all $a_ib_i$ and adding $a_ib_{i+1}$,
where $b_{r+1}=b_1$.
Each of the $2r$ vertices $a_i,b_i$ loses one edge and gains one,
so $G_d$ is $d$-regular.
For large $d$, each copy of $K_{d+1}$ remains connected
after its edge $a_ib_i$ is deleted. The added edges are distinct and
join successive copies, including the last to the first, so $G_d$ is
simple and connected.

We couple $H(F)$ and $H(G_d)$ by using the same independent
weights $(x_v)_{v\in V(F)}$, each uniform on $[0,1]$. Only the $2r$ vertices
$a_i,b_i$ can change degree.
If $m_k(H(G_d))<m_k(H(F))$, at least one of the vertices $a_i,b_i$
has degree $k$ in $H(F)$ and a different degree in $H(G_d)$.
Different values of $k$ require distinct vertices, so at most $2r$
degree counts can decrease.

Fix $0<\kappa<2$ and put $m=\lceil r+\kappa\sqrt{r\log d}\rceil$.
To prove~\eqref{eq:optimal}, it suffices to show that more than $2r$ degree
counts of $H(F)$ equal $m$ with high probability.
On this event, at least one such degree $k$ satisfies $m_k(H(G_d))\ge m$, so
\[
 D(H(G_d))\ge m_k(H(G_d))-r\ge m-r\ge\kappa\sqrt{r\log d}.
\]

To count the degrees $k$ with $m_k(H(F))=m$, we express
the edge rule~\eqref{eq:model} within each complete component of $F$
in terms of independent binary variables~\cite{DHJ}.
We set $y_v=2x_v-1$
for $v\in V(F)$ and list the vertices $v_1,\ldots,v_{d+1}$ of a component of $F$ in
decreasing order of the values $|y_v|$, which are almost surely distinct.

\Needspace{5\baselineskip}
For $1\le j\le d+1$, put $\delta_j=\ind_{\{y_{v_j}>0\}}$.
Given the absolute values, the order is fixed. By independence and symmetry
of the $y_v$, their signs remain independent and each is positive with
probability $1/2$ under this conditioning.
Thus $\delta_1,\ldots,\delta_{d+1}$ are independent and uniform on $\{0,1\}$.
By~\eqref{eq:model}, $v_i$ and $v_j$ are adjacent in $H(F)$
exactly when $y_{v_i}+y_{v_j}\ge0$. For $i<j$, we have $|y_{v_i}|>|y_{v_j}|$,
so $y_{v_i}+y_{v_j}$ has the sign of $y_{v_i}$. Hence $v_i$ and $v_j$
are adjacent exactly when $\delta_i=1$.
Counting the neighbors preceding and following $v_j$, we obtain
\[
 d_{H(F)}(v_j)=\sum_{i=1}^{j-1}\delta_i+\delta_j(d+1-j).
\]
When $\delta_j=0$, the degree of $v_j$ equals the number
of ones preceding $\delta_j$. The vertices with $\delta_j=1$ are pairwise
adjacent, so each has degree at least $\Delta-1$, where
$\Delta=\sum_{j=1}^{d+1}\delta_j$.

\Needspace{5\baselineskip}
We extend $(\delta_j)_{j=1}^{d+1}$ to an infinite sequence of independent
variables uniform on $\{0,1\}$.
For $k=0,1,\ldots$, let
$\xi_k=\bigl|\{j\ge1:\delta_j=0,\ \sum_{\ell=1}^{j-1}\delta_\ell=k\}\bigr|$,
the number of indices $j$ for which $\delta_j=0$ and exactly $k$ preceding indicators equal $1$.
Prescribing an initial segment of $(\xi_k)_{k\ge0}$ fixes consecutive blocks
of zeros, each followed by a one. The probabilities of these blocks
multiply, so the variables $\xi_0,\xi_1,\ldots$ are independent and satisfy
\begin{equation}\label{eq:geom}
 \PP(\xi_k=j)=2^{-j-1}\qquad(j=0,1,\ldots).
\end{equation}
Let $K=\lfloor d/4\rfloor$ and suppose $\Delta\ge K+2$.
For $0\le k\le K$, the $(k+1)$st one appears among the first $d+1$ entries,
so $\xi_k$ counts the vertices $v_j$ with $\delta_j=0$
and $d_{H(F)}(v_j)=k$. The vertices with $\delta_j=1$ have degree at least
$\Delta-1>K$ in $H(F)$. Thus the chosen component of $F$ contributes
exactly $\xi_k$ to $m_k(H(F))$.
Since $\Delta\sim\Bin(d+1,1/2)$, we have $\E[\Delta]=(d+1)/2$.
Applying Hoeffding's inequality~\cite{Hoeffding} and using $K\le d/4$,
we obtain, for large $d$,
\[
\begin{aligned}
 \PP(\Delta<K+2)
 &=\PP(\Delta\le K+1)
 =\PP\!\left(\Delta-\frac{d+1}{2}\le
 -\left(\frac{d+1}{2}-K-1\right)\right)\\
 &\le e^{-\frac{2((d+1)/2-K-1)^2}{d+1}}
 \le e^{-\frac{(d-2)^2}{8(d+1)}}\le e^{-d/16}.
\end{aligned}
\]

Repeating the extension independently in the $r$ components of $F$,
we write $\xi_{i,k}$ and $\Delta_i$ for $\xi_k$ and $\Delta$ in component $i$,
$1\le i\le r$.
For $0\le k\le K$, set $S_k=\sum_{i=1}^r\xi_{i,k}$.
The variables $\xi_{i,k}$ are mutually independent, so $S_0,\ldots,S_K$ are independent.

If $\Delta_i\ge K+2$ for all $i$, each component $i$ of $F$
contributes $\xi_{i,k}$ to $m_k(H(F))$, so $m_k(H(F))=S_k$ for all $0\le k\le K$.
Since $\PP(\Delta_i<K+2)\le e^{-d/16}$ for each $i$,
we take a union bound over the components and obtain
\begingroup
\thinmuskip=2mu
\medmuskip=2mu
\thickmuskip=2mu
\renewcommand{\minalignsep}{0pt}
\begin{flalign}\label{eq:coupling}
 &\quad
 \PP\bigl(m_k(H(F))=S_k\text{ for all }0\le k\le K\bigr)
 \ge1-\sum_{i=1}^r\PP(\Delta_i<K+2)
 \ge1-r e^{-d/16}=1-o(1).&&
\end{flalign}
\endgroup

Let $N=|\{k\in\{0,\ldots,K\}:S_k=m\}|$ and $p_m=\PP(S_0=m)$.
The variables $S_0,\ldots,S_K$ are independent and identically distributed,
so $N\sim\Bin(K+1,p_m)$ with $\E[N]=(K+1)p_m$.
By~\eqref{eq:coupling}, it remains to show that $\PP(N\le2r)=o(1)$.
Since $\Var(N)\le\E[N]$, it suffices to show that $\E[N]/r\to\infty$.

\Needspace{7\baselineskip}
From the distribution~\eqref{eq:geom} of the summands in $S_0$, we have
\begin{equation}\label{eq:nb-law}
 p_m=\binom{r+m-1}{m}2^{-(r+m)}.
\end{equation}
Indeed, each nonnegative solution $(j_1,\ldots,j_r)$ of $\sum_{i=1}^r j_i=m$
corresponds to a binary string of length $r+m$ ending with its $r$th $1$,
where $j_i$ is the number of zeros immediately preceding the $i$th $1$.
We therefore have $\binom{r+m-1}{r-1}=\binom{r+m-1}{m}$ choices for the positions
of the remaining $r-1$ ones.
By independence and~\eqref{eq:geom}, the tuple
$(\xi_{1,0},\ldots,\xi_{r,0})=(j_1,\ldots,j_r)$ has probability
$\prod_{i=1}^r2^{-j_i-1}=2^{-(r+m)}$.

Since $m-r=\kappa\sqrt{r\log d}+O(1)=o(r)$, we apply Stirling's formula
to~\eqref{eq:nb-law} and expand about $m=r$ to obtain
\[
 \log p_m
 =-\frac{(m-r)^2}{4r}
 +O\!\left(\frac{|m-r|^3}{r^2}+\log r\right)
 =-\frac{\kappa^2}{4}\log d+o(\log d).
\]
Hence $\E[N]=d^{1-\kappa^2/4+o(1)}$. As $\kappa<2$ and
$r=\lceil(\log d)^2\rceil$, we have $\E[N]/r\to\infty$.
For large $d$, we apply Chebyshev's inequality to obtain
\begin{equation}\label{eq:many-large-classes}
 \PP(N\le2r)\le\frac{\Var(N)}{(\E[N]-2r)^2}
 \le\frac{\E[N]}{(\E[N]-2r)^2}
 =o(1).
\end{equation}
By~\eqref{eq:coupling} and~\eqref{eq:many-large-classes},
more than $2r$ degree counts of $H(F)$ equal $m$ with high probability.
This proves~\eqref{eq:optimal}.
\end{proof}
 
\begin{proof}[Proof of \cref{cor:flp}]
Let $G=G_n$ be a simple $d$-regular graph on $n$ vertices with
$d=o(n/\log n)$ as $n\to\infty$.
For the irregular random subgraph $H=H(G)$, it suffices to show that
$\PP(D(H)\ge\varepsilon\mu)\to0$ for each fixed $\varepsilon>0$.
For any subsequence of the graphs $G_n$, either $d$ remains bounded or
there is a further subsequence along which $d$ tends to infinity.
It therefore suffices to prove the corollary in these two cases.

When $d\to\infty$, we use $d=o(n/\log n)$ to obtain
$\mu/\log d\ge\mu/\log n\to\infty$. By \mbox{\cref{thm:sharp}} with $\eta=1$,
$D(H)\le3\sqrt{\mu\log d}=o(\mu)$ with high probability, as required.

For bounded $d$, we estimate the variance of
$m_k(H)=\sum_{v\in V(G)}\ind_{\{d_H(v)=k\}}$ for each $k\in\{0,\ldots,d\}$.
By~\eqref{eq:model}, the weights $(x_u)_{u\in N_G[v]}$ determine the edges
of $H$ incident to $v$ and hence the indicator $\ind_{\{d_H(v)=k\}}$.
If $v$ and $w$ are at distance greater than two in $G$, then
$N_G[v]\cap N_G[w]=\emptyset$, so the indicators $\ind_{\{d_H(v)=k\}}$
and $\ind_{\{d_H(w)=k\}}$ are independent and have zero covariance.
Thus the covariance sum over $w$ for a fixed $v$ has at most
$1+d+d(d-1)=1+d^2$ potentially nonzero terms, indexed by the vertices within
distance two of $v$, including $v$ itself. Since
$\Cov\bigl(\ind_{\{d_H(v)=k\}},\ind_{\{d_H(w)=k\}}\bigr)
\le\E[\ind_{\{d_H(v)=k\}}\ind_{\{d_H(w)=k\}}]\le1$,
we sum over $v$ and obtain
\[
 \Var(m_k(H))=\sum_{v,w\in V(G)}
 \Cov\bigl(\ind_{\{d_H(v)=k\}},\ind_{\{d_H(w)=k\}}\bigr)\le n(1+d^2).
\]

The event $D(H)\ge\varepsilon\mu$ occurs exactly when
$|m_k(H)-\mu|\ge\varepsilon\mu$ for some $0\le k\le d$.
Taking a union bound over $k$ and applying Chebyshev's inequality with
$\E[m_k(H)]=\mu$, we obtain
\[
 \begin{aligned}[b]
  \PP(D(H)\ge\varepsilon\mu)
  &\le\sum_{k=0}^d\PP(|m_k(H)-\mu|\ge\varepsilon\mu)
   \le\sum_{k=0}^d\frac{\Var(m_k(H))}{\varepsilon^2\mu^2}\\
  &\le \frac{(d+1)n(1+d^2)}{\varepsilon^2\mu^2}
   =\frac{(d+1)^3(1+d^2)}{\varepsilon^2 n}\longrightarrow0.
 \end{aligned}
\]
This completes the proof of \cref{cor:flp}.
\end{proof}

\section*{Acknowledgments}
J.~H.\ was supported by the National Key R\&D Program of China
(No.~2023YFA1010202).

\section*{Declaration on the use of generative AI}
ChatGPT (OpenAI) provided a preliminary version of one of the proofs. The authors independently simplified the argument, rewrote the proof in a more concise form, and verified the final version. ChatGPT also assisted with checking calculations and revising the language and exposition. The authors reviewed and edited the AI-assisted material and take full responsibility for the content of the manuscript.

\appendix
\makeatletter
\renewcommand{\@seccntformat}[1]{\csname the#1\endcsname.\quad}
\makeatother
\Needspace{5\baselineskip}
\section{Proof of \texorpdfstring{\cref{lem:preparatory-errors}}{Lemma \ref{lem:preparatory-errors}}}\label{app:preparatory-errors}

We use the following variance bound to control both error terms in
\cref{lem:preparatory-errors}.

\begin{lemma}[Madiman--Barron~\cite{MB}]\label[lemma]{cor:variance}
Let $(Z_u)_{u\in V}$ be independent random variables and let $r\ge1$
be an integer. For each $v\in V$, let $I_v\subseteq V$ and let $Y_v$ be a
bounded real-valued random variable depending only on $(Z_u)_{u\in I_v}$.
If $\lvert\{v\in V:u\in I_v\}\rvert\le r$ for every $u\in V$, then
\[
 \Var\left(\sum_{v\in V}Y_v\right)
 \le r\sum_{v\in V}\Var(Y_v).
\]
\end{lemma}

We now prove \cref{lem:preparatory-errors}.

\begin{proof}[Proof of \cref{lem:preparatory-errors}]
Put $X=\max_{0\le k\le d}|\alpha_k-\mu|+\max_{0\le k\le d}|Z_k-\gamma_k|$.
By Markov's inequality, it suffices to show that $\E[X^2]=O(\mu)$.
We use $X^2\le2\sum_{k=0}^d((\alpha_k-\mu)^2+(Z_k-\gamma_k)^2)$
and first estimate $\E[\sum_{k=0}^d(\alpha_k-\mu)^2]$.

For $v\in V$, put $s_v=|N_G(v)\cap V_1|=\sum_{u\in N_G(v)}\sigma_u$ and
$f_v=(f_v(0),\ldots,f_v(d))$.
Thus $q_v=s_v$ for $v\in V_0$ and $q_v=d-s_v$ for $v\in V_1$.
For the degrees allowed by~\eqref{eq:conditional-degree}, we take conditional
expectations given $\sig$ in~\eqref{eq:p-spacing} and use \cref{lem:spacing}
to obtain
\[
 f_v(k)=\frac{\ind_{\{k\le s_v\}}}{s_v+1}\quad(v\in V_0),\qquad
 f_v(k)=\frac{\ind_{\{k\ge s_v\}}}{d-s_v+1}\quad(v\in V_1).
\]
Since $\alpha_k=\sum_{v\in V}f_v(k)$, we combine the formulas for
$v\in V_0$ and $v\in V_1$ as $f_v=b_{s_v}+\zeta_vc_{s_v}$, where
$\zeta_v=2\sigma_v-1$. For $0\le j,k\le d$, the coordinates of
$b_j,c_j\in\R^{d+1}$ are
\[
 b_j(k)=\frac12\left(\frac{\ind_{\{k\le j\}}}{j+1}
                  +\frac{\ind_{\{k\ge j\}}}{d-j+1}\right),\qquad
 c_j(k)=\frac12\left(\frac{\ind_{\{k\ge j\}}}{d-j+1}
                  -\frac{\ind_{\{k\le j\}}}{j+1}\right).
\]
Put $\mathbf u=(1/(d+1),\ldots,1/(d+1))$.
Since $s_v$ depends only on the labels in $N_G(v)$, it is independent of
the mean-zero sign $\zeta_v$. Taking expectations over the labels
and using~\eqref{eq:marginal}, we obtain
$\E[b_{s_v}]=\E[f_v]=\mathbf u$.
Summing $f_v-\mathbf u$ over $v\in V$, we obtain
$(\alpha_k-\mu)_{k=0}^d=\mathbf{B}+\mathbf{C}$, where
the vectors $\mathbf{B}$ and $\mathbf{C}$ are given by
\[
 \mathbf{B}=\sum_{v\in V}(b_{s_v}-\mathbf u),\qquad
 \mathbf{C}=\sum_{v\in V}\zeta_vc_{s_v}.
\]
For $\mathbf{x},\mathbf{y}\in\R^{d+1}$, we write
$\langle\mathbf{x},\mathbf{y}\rangle$ for their Euclidean inner product
and $\|\mathbf{x}\|_2$ for the Euclidean norm of $\mathbf{x}$.
To estimate the second moments of the summands in
$\mathbf{B}$ and $\mathbf{C}$, we use a random variable
\mbox{$S\sim\Bin(d,1/2)$} with the same distribution as each $s_v$.
Since $\E[b_S]=\mathbf u$, we have
$\E[\|b_S-\mathbf u\|_2^2]=\E[\|b_S\|_2^2]-1/(d+1)$.
Using
$\|b_j\|_2^2=(d+4)/(4(j+1)(d-j+1))$,
$\|c_j\|_2^2=d/(4(j+1)(d-j+1))$ and
$\E[(S+1)^{-1}]=(2-2^{-d})/(d+1)$, together with the symmetry of $S$,
we obtain
\begin{equation}\label{eq:vector-energies}
 \E[\|b_S-\mathbf u\|_2^2]
 \le\frac2{(d+1)(d+2)},\qquad
 \E[\|c_S\|_2^2]\le\frac1{d+1}.
\end{equation}
Each label occurs in exactly $d$ of the sums $s_v$. Applying
\cref{cor:variance} with $r=d$ to each coordinate of $\mathbf{B}$ and
using~\eqref{eq:vector-energies}, we obtain
\begin{equation}\label{eq:Bbound}
 \E[\|\mathbf{B}\|_2^2]
 \le dn\E[\|b_S-\mathbf u\|_2^2]\le2\mu.
\end{equation}

\Needspace{4\baselineskip}
In the expansion of $\E[\|\mathbf{C}\|_2^2]$, the cross term for distinct
nonadjacent vertices $u,v$ vanishes, since $c_{s_u}$ and $c_{s_v}$
depend only on labels other than $\sigma_u,\sigma_v$ and
$\E[\zeta_u\zeta_v]=0$.
For $uv\in E(G)$, put
$T_u=\sum_{z\in N_G(u)\setminus\{v\}}\sigma_z$ and
$T_v=\sum_{z\in N_G(v)\setminus\{u\}}\sigma_z$.
Fix the labels other than $\sigma_u$ and $\sigma_v$, so that
$s_u=T_u+\sigma_v$ and $s_v=T_v+\sigma_u$. Regrouping the scalar signs,
we write the inner product as $\ip{\zeta_v c_{s_u}}{\zeta_u c_{s_v}}$,
whose factors depend only on $\sigma_v$ and $\sigma_u$, respectively.
Averaging over these independent labels and then over the remaining
labels, we obtain
\begin{equation}\label{eq:edge-difference}
 \E[\ip{\zeta_uc_{s_u}}{\zeta_vc_{s_v}}]
 =\frac14\E[\ip{c_{T_u+1}-c_{T_u}}{c_{T_v+1}-c_{T_v}}].
\end{equation}
To bound~\eqref{eq:edge-difference} by Cauchy--Schwarz, we estimate
$\E[\|c_{R+1}-c_R\|_2^2]$, where $R\sim\Bin(d-1,1/2)$ has the same
distribution as each of $T_u,T_v$. For $0\le j<d$, we have
\[
 \|c_{j+1}-c_j\|_2^2
 \le\frac12\left(\frac1{(j+1)(j+2)}
                +\frac1{(d-j)(d-j+1)}\right).
 \]
Using the symmetry of $R$ and
$1/((j+1)(j+2))=\int_0^1(1-t)t^j\,dt$, we obtain
\[
 \E[\|c_{R+1}-c_R\|_2^2]
 \le\E\!\left[\frac1{(R+1)(R+2)}\right]
 =4\int_{1/2}^1(1-x)x^{d-1}\,dx\le\frac4{d(d+1)}.
\]
Each of the $nd$ ordered adjacent pairs therefore contributes at most
$1/(d(d+1))$ in absolute value. Including the diagonal terms bounded
by~\eqref{eq:vector-energies}, we obtain
\begin{equation}\label{eq:Cbound}
 \E[\|\mathbf{C}\|_2^2]\le\frac n{d+1}+\frac{nd}{d(d+1)}=2\mu.
\end{equation}
We combine~\eqref{eq:Bbound} with~\eqref{eq:Cbound} to obtain
\begin{equation}\label{eq:alpha-energy}
 \E\!\left[\sum_{k=0}^d(\alpha_k-\mu)^2\right]
 =\E[\|\mathbf{B}+\mathbf{C}\|_2^2]
 \le2\E[\|\mathbf{B}\|_2^2]+2\E[\|\mathbf{C}\|_2^2]\le8\mu.
\end{equation}

\Needspace{4\baselineskip}
To estimate $\E[\sum_{k=0}^d(Z_k-\gamma_k)^2]$, we first bound
$\Var(Z_k\mid\sig)$. Given~$\sig$, the set $V\setminus T$ is fixed
and the variables $(U_u)_{u\in V}$ remain independent.
For $v\in V\setminus T$, the indicator $\ind_{\{d_H(v)=k\}}$
depends only on $(U_u)_{u\in N_G[v]}$ and has conditional variance at most
$f_v(k)$. Since each $U_u$ occurs in at most $d+1$ of these indicators,
we apply \cref{cor:variance} with $r=d+1$ and obtain
\begin{equation}\label{eq:exceptional-conditional-variance}
 \Var(Z_k\mid\sig)\le(d+1)\sum_{v\in V\setminus T}f_v(k).
\end{equation}
Summing~\eqref{eq:exceptional-conditional-variance} over $0\le k\le d$
and using $\sum_{k=0}^df_v(k)=1$, we bound $\sum_{k=0}^d\Var(Z_k\mid\sig)$
by $(d+1)|V\setminus T|$. To estimate the expected size of $V\setminus T$,
we use that $v\notin T$ implies $|q_u-d/2|>2\sqrt{d\log d}$ for some
$u\in N_G[v]$. Applying Hoeffding's inequality to $q_u\sim\Bin(d,1/2)$ and
taking a union bound over $u\in N_G[v]$, we obtain
$\PP(v\notin T)\le2(d+1)d^{-8}$. Taking expectations, we have
\begin{equation}\label{eq:exceptional-energy}
 \medmuskip=2mu
 \thickmuskip=2mu
 \E\!\left[\sum_{k=0}^d(Z_k-\gamma_k)^2\right]
 =\E\!\left[\sum_{k=0}^d\Var(Z_k\mid\sig)\right]
 \le(d+1)\sum_{v\in V}\PP(v\notin T)
 \le2n(d+1)^2d^{-8}\le16\mu d^{-5}.
\end{equation}
Using~\eqref{eq:alpha-energy} and~\eqref{eq:exceptional-energy} to bound
$\E[X^2]$, we apply Markov's inequality and obtain
\[
 \PP\!\left(X\ge\varepsilon\sqrt{\mu\log d}\right)
 \le\frac{\E[X^2]}{\varepsilon^2\mu\log d}
 \le\frac{16+32d^{-5}}{\varepsilon^2\log d}=o(1),
\]
which proves \cref{lem:preparatory-errors}.
\end{proof}

\end{document}